\documentclass[12pt,reqno]{amsart}
\newtheorem{theorem}{Theorem}[section]
\newtheorem{lemma}[theorem]{Lemma}

\usepackage{amsmath,amssymb,amsfonts,}
\usepackage[dvips]{graphics}
\usepackage{amssymb}
\usepackage{amsfonts}
\usepackage{latexsym}
\usepackage{cite}
\usepackage{mathrsfs}

\allowdisplaybreaks

\theoremstyle{definition}
\newtheorem{definition}[theorem]{Definition}

\theoremstyle{remark}
\newtheorem{remark}[theorem]{Remark}

\theoremstyle{observation}

\theoremstyle{conjecture}
\newtheorem{conjecture}[theorem]{Conjecture}

\theoremstyle{corollary}

\theoremstyle{plain}
\newtheorem{claim}{Claim}

\theoremstyle{proposition}

\theoremstyle{problem}

\newcommand{\C}{\mathcal C}
\newcommand{\M}{\mathcal M}

\numberwithin{equation}{section}

\newcommand{\abs}[1]{\lvert#1\rvert}

\large\normalsize
\RequirePackage[normalem]{ulem} %DIF PREAMBLE
\RequirePackage{color}\definecolor{RED}{rgb}{1,0,0}\definecolor{BLUE}{rgb}{0,0,1} %DIF PREAMBLE
\providecommand{\DIFaddbegin}{} %DIF PREAMBLE
\providecommand{\DIFaddend}{} %DIF PREAMBLE
\providecommand{\DIFdelbegin}{} %DIF PREAMBLE
\providecommand{\DIFdelend}{} %DIF PREAMBLE
\providecommand{\DIFaddbeginFL}{} %DIF PREAMBLE
\providecommand{\DIFaddendFL}{} %DIF PREAMBLE
\providecommand{\DIFdelbeginFL}{} %DIF PREAMBLE
\providecommand{\DIFdelendFL}{} %DIF PREAMBLE
\newcommand{\DIFscaledelfig}{0.5}
\RequirePackage{settobox} %DIF PREAMBLE
\RequirePackage{letltxmacro} %DIF PREAMBLE
\newsavebox{\DIFdelgraphicsbox} %DIF PREAMBLE
\newlength{\DIFdelgraphicswidth} %DIF PREAMBLE
\newlength{\DIFdelgraphicsheight} %DIF PREAMBLE
\LetLtxMacro{\DIFOincludegraphics}{\includegraphics} %DIF PREAMBLE
\newcommand{\DIFaddincludegraphics}[2][]{{\color{blue}\fbox{\DIFOincludegraphics[#1]{#2}}}} %DIF PREAMBLE
\newcommand{\DIFdelincludegraphics}[2][]{% %DIF PREAMBLE
\sbox{\DIFdelgraphicsbox}{\DIFOincludegraphics[#1]{#2}}% %DIF PREAMBLE
\settoboxwidth{\DIFdelgraphicswidth}{\DIFdelgraphicsbox} %DIF PREAMBLE
\settoboxtotalheight{\DIFdelgraphicsheight}{\DIFdelgraphicsbox} %DIF PREAMBLE
\scalebox{\DIFscaledelfig}{% %DIF PREAMBLE
\parbox[b]{\DIFdelgraphicswidth}{\usebox{\DIFdelgraphicsbox}\\[-\baselineskip] \rule{\DIFdelgraphicswidth}{0em}}\llap{\resizebox{\DIFdelgraphicswidth}{\DIFdelgraphicsheight}{% %DIF PREAMBLE
\setlength{\unitlength}{\DIFdelgraphicswidth}% %DIF PREAMBLE
\begin{picture}(1,1)% %DIF PREAMBLE
\thicklines\linethickness{2pt} %DIF PREAMBLE
{\color[rgb]{1,0,0}\put(0,0){\framebox(1,1){}}}% %DIF PREAMBLE
{\color[rgb]{1,0,0}\put(0,0){\line( 1,1){1}}}% %DIF PREAMBLE
{\color[rgb]{1,0,0}\put(0,1){\line(1,-1){1}}}% %DIF PREAMBLE
\end{picture}% %DIF PREAMBLE
}\hspace*{3pt}}} %DIF PREAMBLE
} %DIF PREAMBLE
\LetLtxMacro{\DIFOaddbegin}{\DIFaddbegin} %DIF PREAMBLE
\LetLtxMacro{\DIFOaddend}{\DIFaddend} %DIF PREAMBLE
\LetLtxMacro{\DIFOdelbegin}{\DIFdelbegin} %DIF PREAMBLE
\LetLtxMacro{\DIFOdelend}{\DIFdelend} %DIF PREAMBLE
\DeclareRobustCommand{\DIFaddbegin}{\DIFOaddbegin \let\includegraphics\DIFaddincludegraphics} %DIF PREAMBLE
\DeclareRobustCommand{\DIFaddend}{\DIFOaddend \let\includegraphics\DIFOincludegraphics} %DIF PREAMBLE
\DeclareRobustCommand{\DIFdelbegin}{\DIFOdelbegin \let\includegraphics\DIFdelincludegraphics} %DIF PREAMBLE
\DeclareRobustCommand{\DIFdelend}{\DIFOaddend \let\includegraphics\DIFOincludegraphics} %DIF PREAMBLE
\LetLtxMacro{\DIFOaddbeginFL}{\DIFaddbeginFL} %DIF PREAMBLE
\LetLtxMacro{\DIFOaddendFL}{\DIFaddendFL} %DIF PREAMBLE
\LetLtxMacro{\DIFOdelbeginFL}{\DIFdelbeginFL} %DIF PREAMBLE
\LetLtxMacro{\DIFOdelendFL}{\DIFdelendFL} %DIF PREAMBLE
\DeclareRobustCommand{\DIFaddbeginFL}{\DIFOaddbeginFL \let\includegraphics\DIFaddincludegraphics} %DIF PREAMBLE
\DeclareRobustCommand{\DIFaddendFL}{\DIFOaddendFL \let\includegraphics\DIFOincludegraphics} %DIF PREAMBLE
\DeclareRobustCommand{\DIFdelbeginFL}{\DIFOdelbeginFL \let\includegraphics\DIFdelincludegraphics} %DIF PREAMBLE
\DeclareRobustCommand{\DIFdelendFL}{\DIFOaddendFL \let\includegraphics\DIFOincludegraphics} %DIF PREAMBLE
\begin{document}
\begin{sloppypar}
\begin{center}
%%%%%%%%% title %%%%%%%%%%
{\Large\bf A proof of the Ma--Mattiolo--Steffen--Wolf conjecture}
\\[20pt]
%%%%%%%%%% authors %%%%%%%%%%
{Jingchao\ Lai, Weigen\ Yan*}\footnote{*Corresponding author.
\newline\hspace*{5mm}{Supported by NSFC Grants (Nos. 12571366, 12071180).} \newline\hspace*{5mm}{Email addresses: jclai1999@163.com (J. Lai), weigenyan@263.net (W. Yan).}}
\\[10pt]
%%%%%%%%%% affiliation %%%%%%%%%%
\footnotesize { %Mathematics and Mathematics Education,
School of Science, Jimei University, Xiamen 361021, China}\\%[5pt]
\end{center}

\title{}

\begin{abstract}
For integers $r\ge k\ge 0$, let $m(k,r)$ be the maximum integer $s$ such that every $k$-edge-connected $r$-graph has $s$ pairwise edge-disjoint perfect matchings. Thomassen (J. Combin. Theory Ser. B, 141 (2020), 343-351) asked whether $m(r,r)=r-2$. Mattiolo and Steffen (J. Graph Theory, 99 (2022), 107-116) and Ma, Mattiolo, Steffen and Wolf (SIAM J. Discrete Math., 37 (2023), 1548-1565) proved that $m(r,r)\le r-3$ for every even $r\ge4$. Ma, Mattiolo, Steffen and Wolf (Combinatorica, 44 (2024), 429-440) also proved that $m(2t,r)\le3t-6$ for all integers $t\ge 3$ and $r\ge 2t$, and further conjectured that $m(2t,r)\le t-1$ . In this paper, we confirm this conjecture.
\\%%%%%%%%%%%%%%%%%%%%%%%%%%%%%%%%%%%%%%%%
\end{abstract}

\maketitle
%%%%%%%%%%%%%%%%%%%%%%%%%%%%%%%%%%%%%%%%%%
%%%%%%%%%%%%% Section 1
%%%%%%%%%%%%%%%%%%%%%%%%%%%%%%%%%%%%%%%%%%
\section{Introduction}

All graphs considered in this paper are finite and loopless but may have parallel edges. For general graph-theoretic terminology, we follow Bondy and Murty \cite{BM08}.

For a graph $G$, its vertex set is denoted by $V(G)$ and its edge set by $E(G)$. The multiplicity of parallel edges between two vertices $u,v$ in $G$ is written as $\mu_G(u,v)$, and $\mu(G)=\max\{\mu_G(u,v):u,v\in V(G)\}$. For a vertex subset $X\subseteq V(G)$, the subgraph of $G$ induced by $X$ is denoted by $G[X]$, and $\partial_G(X)$ denotes the set of edges with precisely one endpoint in $X$. For any two disjoint subsets $X,Y\subseteq V(G)$, $E_G(X,Y)$ denotes the set of edges with one endpoint in $X$ and the other in $Y$. An {\em edge-cut} in $G$ is a set of edges, $C\subseteq E(G)$, such that $C=\partial_G(X)$ for some $\emptyset \neq X\subsetneq V(G)$. In particular, we call $C=\partial_G(X)$ {\em odd} if $|X|$ is odd. The {\em edge-connectivity} of $G$, denoted by $\lambda(G)$, is the largest integer $k$ such that $|\partial_G(X)|\ge k$ for every nonempty subset $X\subsetneq V(G)$. Similarly, the {\em odd edge-connectivity} $\lambda_o(G)$ is defined as the maximum integer $t$ satisfying $|\partial_G(Y)|\ge t$ for every $Y\subseteq V(G)$ of odd cardinality. Evidently, $\lambda(G)\le \lambda_o(G)$ whenever $G$ has even order. An $r$-regular graph $G$ is called an {\em $r$-graph} if $\lambda_o(G)=r$. A {\em perfect matching} of $G$ is a set of independent edges covering all vertices of $G$. If $G$ has a set of $s$ pairwise edge-disjoint perfect matchings, we say that it has an {\em $s$-packing}. Let $p(G)$ denote the maximum number of pairwise edge-disjoint perfect matchings in $G$. For a positive integer $n$, set ${\bf{[n]}}=\{1,\ldots,n\}$.

There are many challenging problems concerning perfect matchings in $r$-graphs. The notion of $r$-graphs was first introduced by Seymour, who conjectured that every $r$-graph $G$ has $2r$ perfect matchings such that each edge of $G$ is contained in exactly two of them \cite{S1979}. The 1-factorization conjecture, first explicitly formulated by Chetwynd and Hilton \cite{CH1985}, states that every simple $r$-graph $G$ of order $2n$ has an $r$-packing if $r\ge n$. Thomassen \cite{Thomassen2020} conjectured that there exists a natural number $r_0$ such that for every $r \ge r_0$, every $r$-regular, $r$-edge-connected graph of even order has a $2$-packing. For further results on perfect matchings in $r$-graphs, we refer the reader to \cite{CH1989,CT2023,JS2020,Maz2013JGT,MMSW2025}.

For integers $r\ge k\ge 0$, let $m(k,r)$ be the maximum integer $s$ such that every $k$-edge-connected $r$-graph has an $s$-packing. Equivalently,
\begin{equation}\label{eq:def_mkr}
m(k,r) = \min\{p(G) : G \text{ is an } r\text{-graph and } \lambda(G)\ge k\}.
\end{equation}

There are only a few values of $m(k,r)$ known. In \cite{Thomassen2020}, Thomassen asked whether $m(r,r)=r-2$.
This is not true if $r$ is even. In \cite{MMSW2023,MS2022} it is proved that $m(r,r) \le r-3$ if $r\ge 4$ is even and $m(r-1,r) \le r-3$ if $r\ge5$ is odd. The question whether \(m(5,5)=5\) is further raised in \cite{MMSW2023}. It is known that $m(3,3)=1$ and that $m(4,r)=1$ for every $r\ge 4$, the latter following from a result of Rizzi \cite{Rizzi1999}. In 2024, Ma, Mattiolo, Steffen and Wolf \cite{MMSW2024} proved that $m(2t,r)\le 3t-6$ for every $t\ge 3$ and $r\ge 2t$, and further proposed the following conjecture.
\begin{conjecture}[\upshape\kern-0.3em\cite{MMSW2024}]\label{MMSW-conj.}
For all $t\ge 2$ and $r \ge 2t$, $m(2t,r) \le t-1$.
\end{conjecture}

In this paper,  we confirm Conjecture \ref{MMSW-conj.} and obtain the following result.

\begin{theorem}\label{eq:main}
For every pair of integers $t\ge2$ and $r\ge2t$, there exists an $r$-graph $G$ such that
\begin{equation*}
 \lambda(G)=2t\;\;\;\text{and}\;\;\;p(G)\le t-1.
\end{equation*}
In particular, $m(2t,r)\le t-1$.
\end{theorem}

The remainder of the paper is organized as follows. In Section 2, we establish the structural lemmas needed for the proof of our main result. In Section 3, we complete the proof of Theorem \ref{eq:main}.

\section{Preliminaries}
%In this section, we first introduce the Petersen graph (see Fig. \ref{GzT}(a)), denoted by $P$, and properties of its perfect matchings.
In this section, we first introduce some properties of the Petersen graph as follows. %(see Fig. \ref{GzT}(a)), denoted by $P$, and properties of its perfect matchings.

\begin{lemma}\label{Petersen}
The Petersen graph $P$ has exactly six perfect matchings $M_1,M_2,\ldots,M_6$, which satisfy the following properties:\\
{\em (i)} $|M_i\cap M_j|=1$ for $1\le i<j\le 6$ \ {\;\upshape\kern-0.8em\cite{Rizzi1999}}, and\\
{\em (ii)} each edge is contained in exactly two of $M_1,M_2,\ldots,M_6$ \ {\;\upshape\kern-0.8em\cite{MMSW2024}}.
\end{lemma}

Now, for integers $t\ge2$ and $r\ge2t$, let
$$\C=\{G:G\text{ is an }r\text{-graph and }\lambda(G)\ge 2t\}.$$
Given a $t$-packing $\M$ of $G$ and an edge set $A\subseteq E(G)$, define
\begin{equation*}\label{eq:N}
 N_{\M}(A)=\abs{A\cap\bigcup_{M\in\M}M}=\sum_{M\in\M}\abs{A\cap M}.
\end{equation*}
We say that $\M$ \emph{saturates} $A$ if $N_{\M}(A)=\abs{A}$. Clearly, $N_{\M}(\partial_G(\{z\}))=t$ for each $z\in V(G)$.

\begin{figure}
  \centering
\scalebox{0.5} {\includegraphics{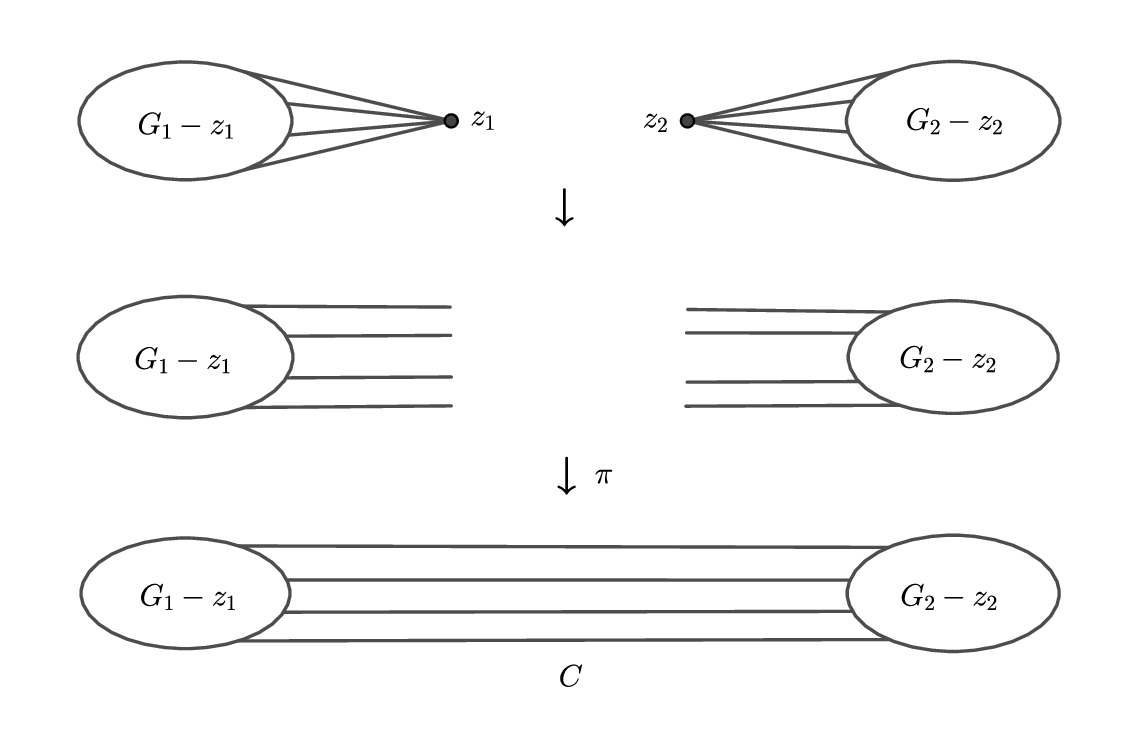}}
\caption{\ Illustration for the vertex-splicing operation.}\label{vertex-splice}
\end{figure}

We now introduce an operation called {\em vertex-splicing}. Let $G_1,G_2$ be vertex-disjoint $r$-regular graphs, and let $z_i\in V(G_i)$ for $i=1,2$. Suppose that $\pi$ is a bijection from $\partial_{G_1}(z_1)$ to $\partial_{G_2}(z_2)$. We denote by $G:=(G_1 \circ G_2)_{z_1,z_2,\pi}$ the graph obtained from the union of $G_1-z_1$ and $G_2-z_2$ by joining, for each edge $e\in \partial_{G_1}(z_1)$, the end of $e$ in $G_1-z_1$ to the end of $\pi(e)$ in $G_2-z_2$. We refer to $(G_1 \circ G_2)_{z_1,z_2,\pi}$ as the graph obtained by splicing $G_1$ at $z_1$ with $G_2$ at $z_2$ with respect to the bijection $\pi$, or simply as a graph obtained by splicing $G_1$ and $G_2$. Thus,
$$V(G) = (V(G_1)\setminus \{z_1\})\cup (V(G_2)\setminus \{z_2\})\;\;\text{and}\;\;E(G)=E(G_1-z_1)\cup E(G_2- z_2)\cup C,$$
where $C$ is the edge-cut created by the vertex-splicing operation, which we call a {\em splicing-cut}. By the natural bijections arising from the vertex-splicing operation, we may identify $C$ with $\partial_{G_1}(z_1)$ or $\partial_{G_2}(z_2)$. The vertices $z_1$ and $z_2$ are referred to as the splicing-vertices (see Fig. \ref{vertex-splice}).

\begin{lemma}\label{restriction}
Let $G_1,G_2$ be vertex-disjoint $r$-regular graphs of even order, and let $G := (G_1 \circ G_2)_{z_1,z_2,\pi}$ with splicing-cut $C$. Then every perfect matching $M$ of $G$ satisfying $|M\cap C|=1$ naturally induces a perfect matching of $G_i$ for $i=1,2$. In particular, every $t$-packing $\mathcal{M}$ of $G$ with $|M \cap C| = 1$ for each $M \in \mathcal{M}$ induces a $t$-packing $\M_i$ of $G_i$ for $i=1,2$.
\end{lemma}
\begin{proof}
By the definition of vertex-splicing, there is a natural bijective correspondence between $C$ and
$\partial_{G_i}(z_i)$ for $i=1,2$. Let $M$ be a perfect matching of $G$ with $|M\cap C|=1$, and let $e$ be the unique edge in $M\cap C$. For $i=1,2$, let $e_i=z_iw_i\in\partial_{G_i}(z_i)$ be the edge corresponding to $e$, and let
$$M_i=(M\cap E(G_i-z_i))\cup\{e_i\}.$$
Since $|M\cap C|=1$, $M\cap E(G_i-z_i)$ covers every vertex of $G_i-z_i$ except $w_i$.
Hence $M_i$ is a perfect matching of $G_i$ for $i=1,2$. In particular, if $\mathcal{M}$ is a $t$-packing of $G$ with $|M\cap C|=1$ for each $M\in\mathcal{M}$, then
$$\M_i:=\{M_i:M\in\M\}$$
is a $t$-packing of $G_i$ for $i=1,2$.
\end{proof}

\begin{lemma}\label{lem:splice}
Let $G_1$ and $G_2$ be vertex-disjoint graphs in $\C$. Then for any $z_1\in V(G_1),z_2\in V(G_2)$ and any bijection
$$\pi: \partial_{G_1}(z_1)\rightarrow\partial_{G_2}(z_2),$$
we have $G:=(G_1\circ G_2)_{z_1,z_2,\pi}\in\C$. Moreover, if $\lambda(G_i)=2t$ for some $i\in\{1,2\}$, then $\lambda(G)=2t$.
\end{lemma}
\begin{proof}
Let $X_i=V(G_i)\setminus\{z_i\}$ for $i=1,2$. By construction, $G$ is obviously loopless and $r$-regular. Since $G_1$ and $G_2$ have even order, $|X_1|$ and $|X_2|$ are odd. For any nonempty subset $W\subset V(G)$, let $W_i=W\cap X_i$ for $i=1,2$. Then $V(G_i)=W_i\cup (X_i\setminus W_i)\cup \{z_i\}$ for $i=1,2$, and
$$V(G)=W_1\cup W_2\cup (X_1\setminus W_1)\cup (X_2\setminus W_2).$$
Let $p=|E_G(W_1,W_2)|,\;q=|E_G(X_1\setminus W_1,X_2\setminus W_2)|,\;a=|E_G(W_1,X_2\setminus W_2)|,\;b=|E_G(W_2,X_1\setminus W_1)|$ and $c_i=|E_G(W_i,X_i\setminus W_i)|$ for $i=1,2$ (see Fig. \ref{W-0-2}(a)). Hence
\begin{equation}\label{abpq}
a+b+p+q=r.
\end{equation}

\begin{figure}
  \centering
\scalebox{0.57} {\includegraphics{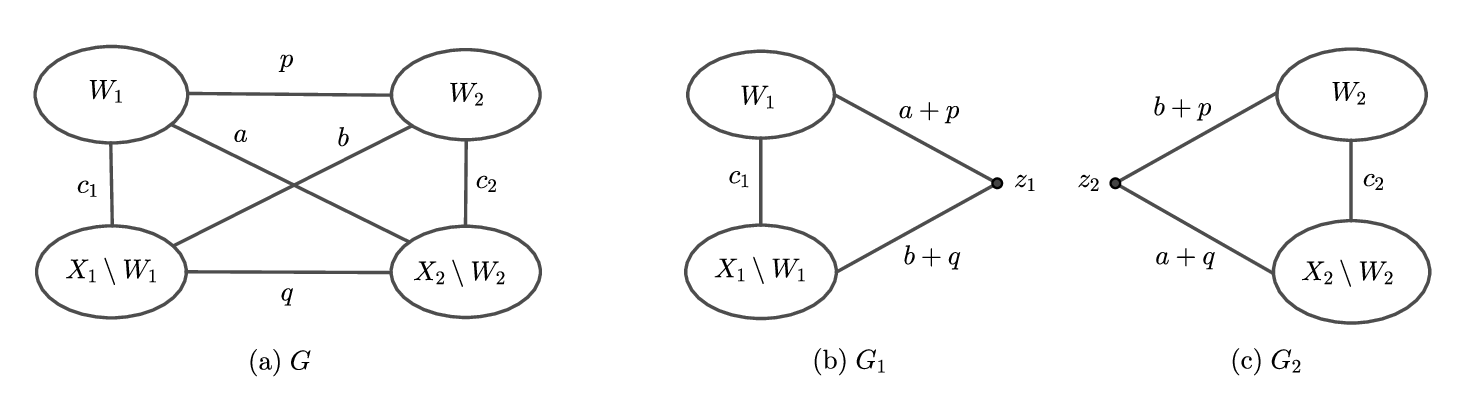}}
\caption{\ Partitions of the vertex sets $V(G),\;V(G_1),\;V(G_2)$.}\label{W-0-2}
\end{figure}

\begin{figure}
  \centering
\scalebox{0.44} {\includegraphics{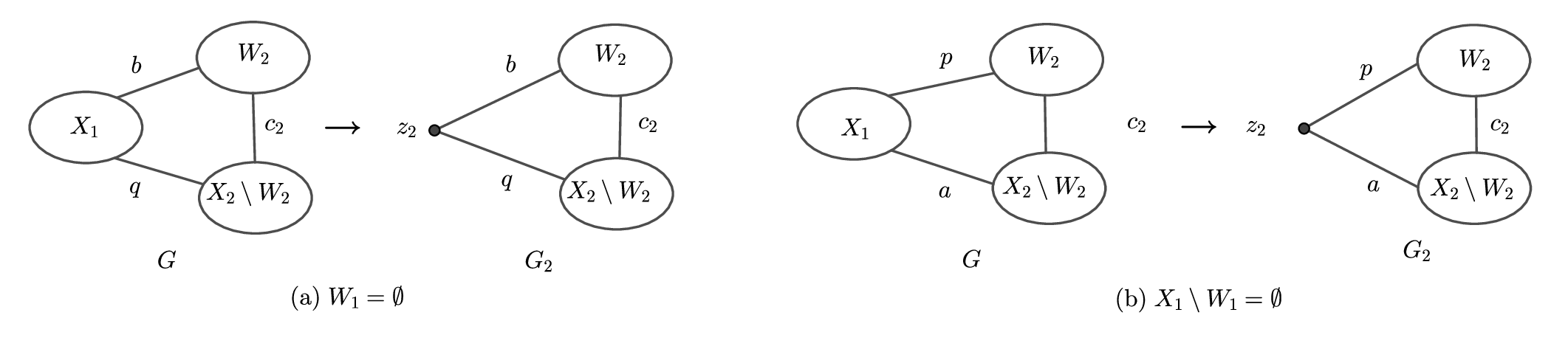}}
\caption{\ Illustration for the two cases $W_1=\emptyset$ and $X_1\setminus W_1=\emptyset$.}\label{W-1}
\end{figure}

(i) If $W_1=\emptyset$ (i.e., $W=W_2$) or $X_1\setminus W_1=\emptyset$ (i.e., $X_1=W_1$), then we contract $X_1$ to a single vertex $z_2$ and delete any loops created by this contraction; this recovers exactly $G_2$ (see Fig. \ref{W-1}). We can see that
\begin{equation}\label{2t}
|\partial_G(W)| =
\begin{cases}
|\partial_{G_2}(W)| & \text{if } W_1 = \emptyset,\\
|\partial_{G_2}(W_2 \cup \{z_2\})| & \text{if } X_1\setminus W_1 = \emptyset.
\end{cases}
\end{equation}
Since $G_2\in \C$, in either case we obtain $|\partial_G(W)|\ge \lambda(G_2)\ge2t$ by \eqref{2t}.

We show that $|\partial_G(W)|\ge r$ if $|W|$ is odd. If $W_1 = \emptyset$ (i.e., $W=W_2$), then by \eqref{2t}, $|\partial_G(W)|=|\partial_{G_2}(W)|\ge r$. For $X_1\setminus W_1=\emptyset$ (i.e., $X_1=W_1$), since $|W_1|=|X_1|$ is odd, we have $|W_2|+1\equiv |W_2|+|W_1|$ (mod 2). That is, $|W_2 \cup \{z_2\}|\equiv |W|$ (mod 2). So $|W_2 \cup \{z_2\}|$ is odd. Thus, $|\partial_G(W)|=|\partial_{G_2}(W_2 \cup \{z_2\})|\ge r$.

The same argument applies when $W_2=\emptyset$ (i.e., $W=W_1$) or $X_2\setminus W_2=\emptyset$ (i.e., $X_2=W_2$).

(ii) Now assume that none of $W_1,W_2,X_1\setminus W_1,X_2\setminus W_2$ is empty.  By the definition of vertex-splicing (see Fig. \ref{W-0-2}(b) and (c)), we have
\begin{equation}\label{W1W2}
|\partial_{G_1}(W_1)|=|\partial_G(W_1)|=c_1+a+p;\;\;|\partial_{G_2}(W_2)|=|\partial_G(W_2)|=c_2+b+p;
\end{equation}
\begin{equation}\label{W1Z1}
|\partial_{G_1}(W_1\cup\{z_1\})|=|\partial_{G_1}(X_1\setminus W_1)|=|\partial_G(X_1\setminus W_1)|=c_1+b+q;
\end{equation}
\begin{equation}\label{W2Z2}
|\partial_{G_2}(W_2\cup\{z_2\})|=|\partial_{G_2}(X_2\setminus W_2)|=|\partial_G(X_2\setminus W_2)|=c_2+a+q.
\end{equation}
Note that $G_1\in \C$ and $|W_1|$ and $|W_1\cup\{z_1\}|$ have opposite parity. One of the two cuts $\partial_{G_1}(W_1)$ and $\partial_{G_1}(W_1\cup\{z_1\})$ is an odd-cut and hence has size at least $r$, while the other has size at least $2t$. By \eqref{W1W2} and \eqref{W1Z1}, we have
\begin{equation}\label{c1t}
2c_1+a+b+p+q=|\partial_{G_1}(W_1)|+|\partial_{G_1}(W_1\cup\{z_1\})|\ge r+2t.
\end{equation}
By \eqref{abpq} and \eqref{c1t}, we have $c_1\ge t$. Similarly, $c_2\ge t$. So
$|\partial_G(W)|=a+b+c_1+c_2\ge 2t$.

We show that $|\partial_G(W)|\ge r$ if $|W|$ is odd. If $|W_1|+|W_2|=|W|$ is odd, then we may assume that $|W_1|$ is odd and $|W_2|$ is even. So $|W_2\cup \{z_2\}|$ is odd. Since $G_1,G_2\in \C$, by \eqref{W1W2} and \eqref{W2Z2}, we have
\begin{equation*}
c_1+a+p=|\partial_{G_1}(W_1)|\ge r,\;\;c_2+a+q=|\partial_{G_2}(W_2\cup\{z_2\})|\ge r.
\end{equation*}
That is, $c_1+c_2+2a+p+q\ge 2r$. By \eqref{abpq}, we have $c_1+c_2+a+b\ge r+2b$. Hence
\begin{equation*}
|\partial_G(W)|=a+b+c_1+c_2\ge r+2b\ge r.
\end{equation*}

So by (i) and (ii), $G$ is an $r$-graph and $\lambda(G)\ge 2t$. Thus, $G\in \C$.  If $\lambda(G_i)=2t$ for some $i\in\{1,2\}$, say $i=1$, then $G_1$ has an edge-cut $\partial_{G_1}(U)$ of size $2t$, where $U\subseteq V(G_1)$. By replacing $U$ with its complement if necessary, we may assume that $z_1\notin U$. By the definition of vertex-splicing, we have
$$|\partial_G(U)| = |\partial_{G_1}(U)| = 2t.$$
Since $\lambda(G) \ge 2t$, it follows that $\lambda(G) = 2t$.  This completes the proof.
\end{proof}

\begin{definition}\label{def:witness}
Let $t\ge 2$, $1\le q\le t$ and let $G\in\C$. We say that $G$ is {\em $q$-forbidden} if there exist $z\in V(G)$ and $T\subseteq\partial_G(z)$ with $\abs T=q$ such that no $t$-packing of $G$ saturates $T$.
\end{definition}

\begin{definition}\label{def:deficit}
Let $t\ge 2$, $1\le s\le t$, $1\le h\le k$ and let $G\in\C$. We say that $G$ has {\em deficit} $(s,k,h)$ if there exist $z\in V(G)$ and $S,F\subseteq\partial_G(z)$ with $S\cap F=\emptyset$, $\abs S=s$ and $\abs F=k$ such that every $t$-packing $\M$ of $G$ that saturates $S$ satisfies
\begin{equation}\label{eq:deficit}
 N_{\M}(F)\le k-h.
\end{equation}
\end{definition}

\begin{remark}
Definition \ref{def:deficit} means that every $t$-packing $\mathcal M$ that saturates $S$ avoids at least $h$ edges of $F$ (i.e., there exist at least $h$ edges $e_1,e_2,\ldots,e_h$ of $F$ such that for each $i\in {\bf [h]}$, $e_i\notin \cup_{M\in \mathcal M}M$). In the special case $h=k$, saturation of $S$ forces all edges of $F$ to remain unused. We do not require the existence of a $t$-packing saturating $S$: if no such packing exists, then condition \eqref{eq:deficit} holds vacuously and $G$ is already $s$-forbidden.
\end{remark}

\begin{lemma}\label{t-forbidden}
For every integer $t\ge 2$ and $r\ge2t$, there exists a $t$-forbidden graph $G\in \C$ with $\lambda(G)=2t$.
\end{lemma}
\begin{proof}
\begin{figure}
  \centering
\scalebox{0.13} {\includegraphics{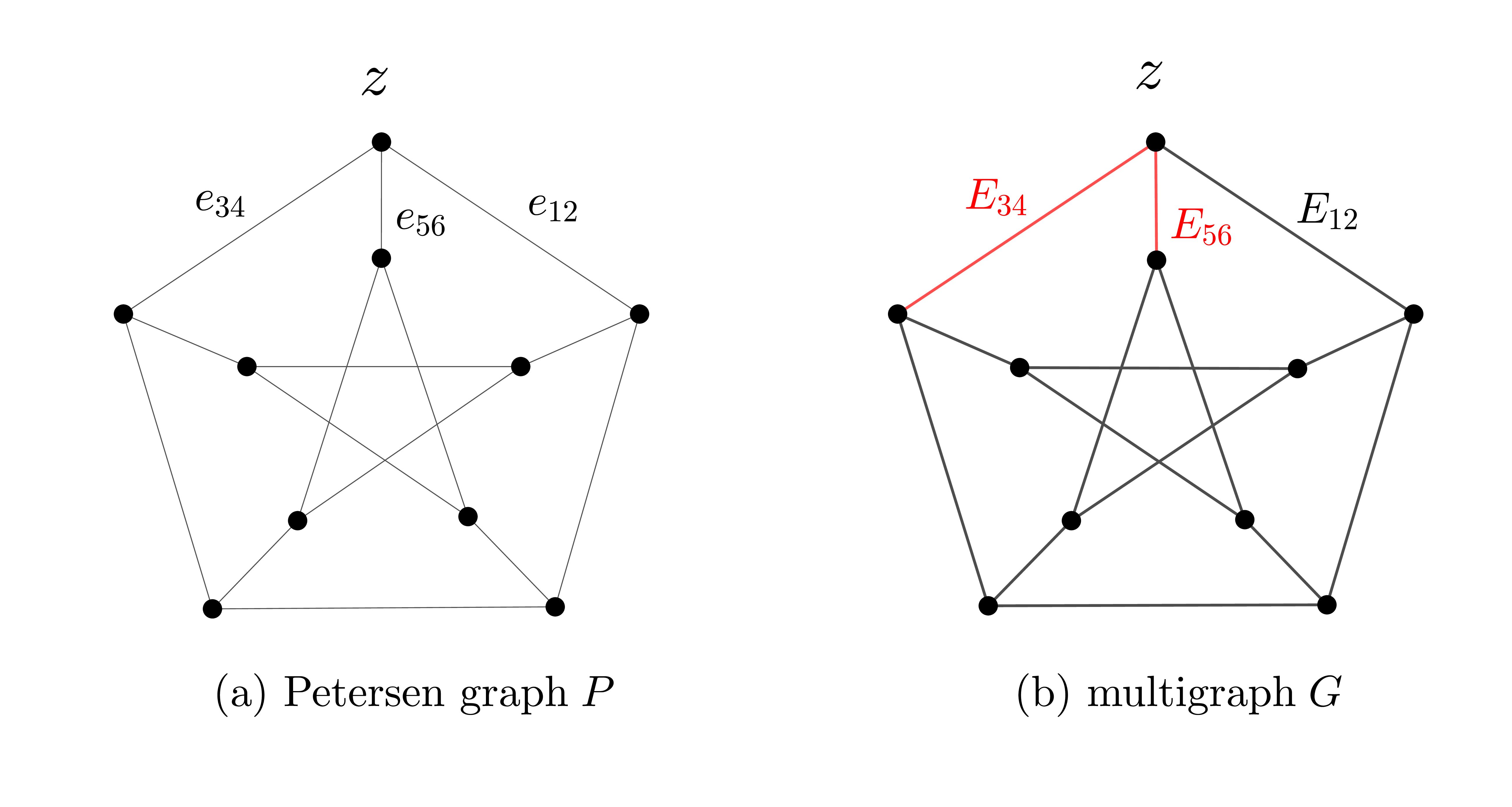}}
\caption{\ The Petersen graph $P$ and the multigraph $G$. The edges in $T=E_{34}\cup E_{56}$ are highlighted in red.}\label{GzT}
\end{figure}
By Lemma \ref{Petersen}, the Petersen graph $P$ has exactly six perfect matchings $M_1,M_2,\ldots,M_6$ such that any two distinct perfect matchings share exactly one edge, and each edge belongs to exactly two of them. For $1\le i<j\le6$, let
$$M_i\cap M_j=\{e_{ij}\}.$$
Fix a vertex $z$ of $P$. Without loss of generality, let $e_{12},e_{34},e_{56}$ be the three edges incident to $z$ (see Fig. \ref{GzT}(a)). For each $i\in [6]$, add $\alpha_i$ parallel copies of each edge in $M_i$ to $P$, where
\begin{equation}\label{eq:alpha}
 (\alpha_1,\ldots,\alpha_6)=
 \left(\left\lfloor\frac{r-t-1}{2}\right\rfloor,
 \left\lceil\frac{r-t-1}{2}\right\rceil,
 \left\lfloor\frac{t-2}{2}\right\rfloor,
 \left\lceil\frac{t-2}{2}\right\rceil,0,0\right).
\end{equation}
Denote the resulting multigraph by $G$.  That is,
$$G=P+\sum_{i=1}^6\alpha_iM_i.$$
Since $3+\sum_{i=1}^6\alpha_i=3+(r-t-1)+(t-2)=r$, $G$ is $r$-regular. For $1\le i<j\le 6$, let $E_{ij}$ be the set of parallel edges in $G$ corresponding to the unique common edge $e_{ij}$ of $M_i$ and $M_j$ (see Fig. \ref{GzT}(b)). Then
\begin{equation}\label{eq:bundle}
 \abs{E_{ij}}=1+\alpha_i+\alpha_j.
\end{equation}
By a simple calculation, we obtain
\begin{equation}\label{multiplicity}
\max_{1\le i<j\le 6}|E_{ij}|=r-t.
\end{equation}
That is, $\mu(G)=r-t$.  Note that  every odd cut of $P$ contains at least three edges. Each added perfect matching contributes at least one edge to every odd cut. Consequently, every odd-cut of $G$ contains at least $3+\sum_{i=1}^6\alpha_i=r$ edges, and $G$ is an $r$-graph.

\begin{claim}
$\lambda(G)=2t$.
\end{claim}
\begin{proof}
Consider any edge-cut $C=\partial_G(U)$ of $G$, where $\emptyset \neq U \subsetneq V(G)$. Without loss of generality, assume that $1\le |U|\le 5$. If $|U|$ is odd, then $|C|=|\partial_G(U)|\ge r$, since $G$ is an $r$-graph. It remains to consider the cases $|U|=2$ or $4$. Note that the length of the shortest cycle in $P$ is 5. So $P[U]$ is a forest. If the forest $P[U]$ contains an isolated vertex, then by the construction of $G$, all $r$ edges incident with that isolated vertex cross the cut $C$ in $G$. So $|C|\ge r$. Otherwise, the forest $P[U]$ has at least two leaves. By \eqref{multiplicity}, each leaf of $P[U]$ has at most $r-t$ incident edges in $G[U]$, so at least $r-(r-t)=t$ incident edges cross the cut $C$. Since $P[U]$ has at least two leaves, we have $|C|\ge 2t$. Thus every edge-cut has size at least $2t$. That is, $\lambda(G)\ge2t$. Let $w$ be the endpoint of $e_{12}$ distinct from $z$. Then
$$|{\partial_G(\{z,w\})}|=2r-2\abs{E_{12}}=2r-2(1+\alpha_1+\alpha_2)=2t.$$
It follows that $\lambda(G)=2t$.
\end{proof}
Thus, $G\in \C$ and $\lambda(G)=2t$. Let $T=E_{34}\cup E_{56}$. By \eqref{eq:alpha} and \eqref{eq:bundle}, $\abs{E_{34}}=t-1$ and $\abs{E_{56}}=1$. So $T\subseteq\partial_G(z)$ and $\abs T=t$. Let $\M$ be any $t$-packing of $G$. Recall that $M_1,\dots,M_6$ are exactly all perfect matchings of $P$ and $G=P+\sum_{i=1}^6\alpha_iM_i$. Hence, for any $M\in \M$, $M$ must be a copy of some $M_i$. For $i\in [6]$, let
$$\M_i=\{M\in \M\;:\;M\;\text{is a copy of}\;M_i\}.$$
So $\M=\bigcup_{i=1}^6\M_i$ and $\M_i\cap \M_j=\emptyset$ for $1\le i<j\le6$. Recall that $E_{ij}$ is the set of parallel edges in $G$ corresponding to the unique common edge $e_{ij}$ of $M_i$ and $M_j$. Hence we have
\begin{equation}\label{eq:counts}
 |\M_i|+|\M_j|=N_{\M}(E_{ij})\le |E_{ij}|=1+\alpha_i+\alpha_j.
\end{equation}
That is, $(|\M_i|-\alpha_i)+(|\M_j|-\alpha_j)\le 1$ for each pair $(i,j)$ with $1\le i< j\le6$. This implies that at most one of the integers $|\M_i|-\alpha_i$ is positive, where $i\in\bf{[6]}$. Note that $E_{34}\cap E_{56}=\emptyset$.
If $\M$ saturated $T$, then
\begin{equation*}
t=N_{\M}(T)=N_{\M}(E_{34}\cup E_{56})=N_{\M}(E_{34})+N_{\M}(E_{56})\le|E_{34}|+|E_{56}|=t,
\end{equation*}
which implies that $N_{\M}(E_{34})=|E_{34}|$ and $N_{\M}(E_{56})=|E_{56}|$.  By \eqref{eq:counts}, we have
$$(|\M_3|-\alpha_3)+(|\M_4|-\alpha_4)=1\;\;\text{and}\;\;(|\M_5|-\alpha_5)+(|\M_6|-\alpha_6)=1.$$
So at least two of the integers $|M_i|-\alpha_i$ are positive, a contradiction. Hence no $t$-packing saturates $T$, and $G$ is the required $t$-forbidden graph.
\end{proof}

\begin{lemma}\label{lem:add}
Let $t\ge 2$ and let $G_1$ and $G_2$ be vertex-disjoint graphs in $\C$. Suppose that $G_i$ has deficit $(s,k_i,h_i)$ for $i=1,2$, where $1\le s\le t$ and $1\le h_i\le k_i$. If
\begin{equation}\label{eq:capacity}
 k_1,k_2\le r-t\;\;\text{and}\;\;k_1+k_2\le r-s,
\end{equation}
then there exists a graph $G\in\C$ with deficit $(s,k_1+k_2,h_1+h_2)$. Moreover, if $\lambda(G_i)=2t$ for some $i\in\{1,2\}$, then $\lambda(G)=2t$.
\end{lemma}
\begin{proof}
Let $a=\max\{t-s,k_1\}$ and

\begin{equation}\label{b}
b=r-s-a=
\begin{cases}
r-s-k_1 & \text{if } a=k_1,\\
r-t & \text{if } a=t-s.
\end{cases}
\end{equation}
So by \eqref{eq:capacity}, we have $b\ge k_2$. Construct a multigraph $Q$ on four vertices $u,v,x,y$, and assign multiplicities to the three pairs of edges as follows (see Fig. \ref{QG}(a)):
\begin{equation}
\mu_Q(u,x)=\mu_Q(v,y)=a,\;\;\mu_Q(u,v)=\mu_Q(x,y)=s,\;\;\mu_Q(u,y)=\mu_Q(v,x)=b.
\end{equation}
Since $a+b+s=r$, $Q$ is $r$-regular. By \eqref{eq:capacity} and $r-t\ge t>t-s$, we have $a \le r - t$. Moreover, $a \ge t - s$ implies that $b \le r - t$. Since $s \le t \le r - t$, we obtain
\begin{equation}\label{abs}
\max\{a,b,s\}\le r-t.
\end{equation}
It is easy to see that every odd-cut of $Q$ has size $r$ and
$$\lambda(Q) = \min\{r, 2(r-a), 2(r-b), 2(r-s)\} \ge 2t,$$
where the last inequality follows from \eqref{abs}. Hence $Q \in \mathcal{C}$.

Since $G_i$ has deficit $(s,k_i,h_i)$ for $i=1,2$, there exist $z_i\in V(G_i)$ and $S_i,F_i\subseteq\partial_{G_i}(z_i)$ with $S_i\cap F_i=\emptyset$, $|S_i|=s$ and $|F_i|=k_i$ such that every $t$-packing $\M_i$ of $G_i$ that saturates $S_i$ satisfies
\begin{equation}\label{F1F2}
 N_{\M_i}(F_i)\le k_i-h_i.
\end{equation}
Let $X=V(G_1)\setminus \{z_1\}$ and $Y=V(G_2)\setminus \{z_2\}$. Since $G_1$ and $G_2$ have even order, $|X|$ and $|Y|$ are odd.

Now, we choose a bijection
$$\pi_1:\partial_{G_1}(z_1)\rightarrow \partial_Q(x)$$
such that $\pi_1(S_1)=E_Q(\{x\},\{y\})$ and $\pi_1(F_1)\subseteq E_Q(\{x\},\{u\})$, and the remaining edges may be paired arbitrarily. Let $H:=(G_1\circ Q)_{z_1,x,\pi_1}$. By Lemma \ref{lem:splice}, we have $H\in \C$. Moreover, $|E_H(\{y\},X)|=s$. Next, choose a bijection
$$\pi_2:\partial_{G_2}(z_2)\rightarrow\partial_H(y)$$
such that $\pi_2(S_2)=E_H(\{y\},X)$ and $\pi_2(F_2)\subseteq E_H(\{y\},\{u\})$, and the remaining edges may be paired arbitrarily. Let $G:=(G_2\circ H)_{z_2,y,\pi_2}$ (see Fig. \ref{QG}(b)). Since $S_i\cap F_i=\emptyset$, $a\ge k_1$, and $b\ge k_2$, these prescribed pairings are feasible. By Lemma \ref{lem:splice}, we have $G\in\C$.

For notational convenience, we retain the notation $F_1$ and $F_2$ for the corresponding edge sets in $G$ arising from the splicings determined by $\pi_1$ and $\pi_2$, respectively (see Fig.~5(b)). Since the $s$ edges in $E_G(X,Y)$ arise from a bijective pairing of $S_1$ and $S_2$, we may identify $E_G(X,Y)$ with either $S_1$ or $S_2$.

\begin{figure}
  \centering
\scalebox{0.55} {\includegraphics{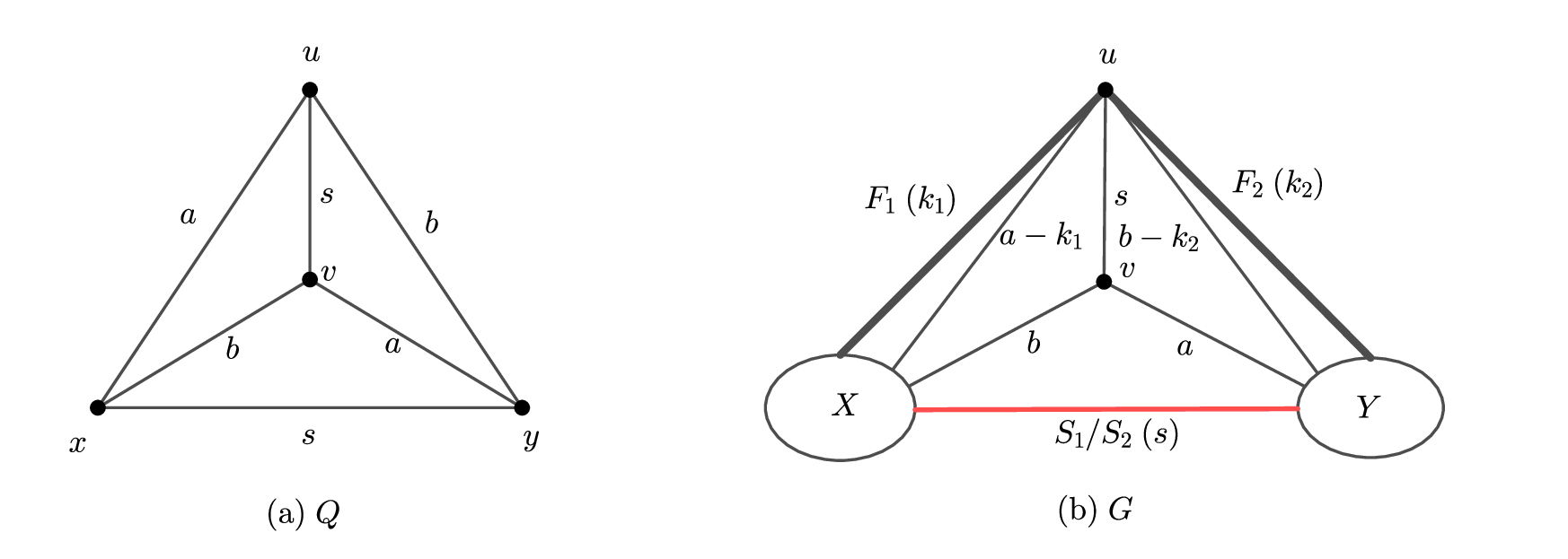}}
\caption{\ Illustration for the graphs $Q$ and $G$. The labels indicate the cardinalities of the corresponding edge sets.}\label{QG}
\end{figure}

Let $S=E_G(\{u\},\{v\})$ and $F=F_1\cup F_2$. Thus $S\cap F=\emptyset$, $S,F\subseteq \partial_G(u)$, $|S|=s$ and $|F|=k_1+k_2$. Let $\M$ be any $t$-packing of $G$ that saturates $S$. Let $j=N_{\M}(E_{G}(X,Y))$. Obviously, $0\le j\le s$.  At each of $u$ and $v$, the packing $\M$ uses exactly $t$ incident edges, of which $s$ belong to $S$. Thus $\M$ uses exactly $2(t-s)$ edges joining $\{u,v\}$ to $X\cup Y$. Hence we have
\begin{equation}\label{eq:sync}
 N_{\M}(\partial_{G}(X))+N_{\M}(\partial_{G}(Y))=2(t-s)+2j\le 2(t-s)+2s=2t.
\end{equation}
Note that $|X|$ and $|Y|$ are odd. Therefore, for every $M\in \M$, we have $|M\cap \partial_G(X)|\ge1$ and $|M\cap \partial_G(Y)|\ge1$. That is,
\begin{equation}
N_{\M}(\partial_G(X))=\sum_{M\in M}|M\cap \partial_G(X)|\ge t,\;\;N_{\M}(\partial_G(Y))=\sum_{M\in M}|M\cap \partial_G(Y)|\ge t.
\end{equation}
Hence the left-hand side of \eqref{eq:sync} is at least $2t$, and equality holds throughout. In particular, $j=s$, and for every $M\in\M$,
\begin{equation}\label{eq:once}
 \abs{M\cap\partial_{G}(X)}=\abs{M\cap\partial_{G}(Y)}=1.
\end{equation}
So by Lemma \ref{restriction}, the  $t$-packing $\M$ induces a $t$-packing $\M_i$ of $G_i$ for each $i=1,2$. Since $j=s$,  $\M$ saturates $E_G(X,Y)$. This implies that $\M_i$ saturates $S_i$ for $i=1,2$. By the deficits $(s,k_i,h_i)$ of $G_i$,
$$N_{\M_i}(F_i)\le k_i-h_i$$
for $i=1,2$. Moreover, one can see that $N_{\M}(F_i)=N_{\M_i}(F_i)$ for $i=1,2$. Since $F_1\cap F_2=\emptyset$, we have
\begin{align*}
 N_{\M}(F)&=N_{\M}(F_1)+N_{\M}(F_2)\le (k_1-h_1)+(k_2-h_2)=(k_1+k_2)-(h_1+h_2).
\end{align*}
By Definition~\ref{def:deficit}, $G$ has deficit $(s,k_1+k_2,h_1+h_2)$. If $\lambda(G_i)=2t$ for some $i\in \{1,2\}$, then by Lemma \ref{lem:splice}, we have $\lambda(G)=2t$.

This completes the proof.
\end{proof}

\section{Proof of Theorem \ref{eq:main}}

\begin{lemma}\label{1-forbidden}
For every  $t\ge 2$ and $r\ge 2t$, there exists a $1$-forbidden graph $G\in \C$ with $\lambda(G)=2t$.
\end{lemma}
\begin{proof}
Let $I$ consist of all $i\in\bf{[t]}$ for which there exists an $i$-forbidden graph $G\in\mathcal{C}$ with
$\lambda(G)=2t$.
%That is, $$I=\{i\in[t]\;:\;\exists\;i\text{-forbidden}\;G\in \C\;\text{with}\;\lambda(G)=2t \}.$$
By Lemma \ref{t-forbidden}, there exists a $t$-forbidden graph in $\C$ with edge-connectivity exactly $2t$. So $t\in I$ and $I\neq \emptyset$. Let $$q=\min_{i\in I}i.$$
So $1\le q\le t$. We claim that $q=1$.

If $q\ge 2$, then let $G_1\in \C$ be a $q$-forbidden graph with $\lambda(G_1)=2t$. So there exist $z_1\in V(G_1)$ and $T_1\subseteq\partial_{G_1}(z_1)$ with $\abs {T_1}=q$ such that no $t$-packing of $G_1$ saturates $T_1$. Let $e_1\in T_1$ and let
$$S_1=T_1\setminus \{e_1\}\;\;\;\text{and}\;\;\;F_1=\{e_1\}.$$
Hence $|S_1|=q-1$ and $|F_1|=1$. Obviously, every $t$-packing $\M_1$ of $G_1$ that saturates $S_1$ must avoid $e_1$. Otherwise, it saturates $T_1$, a contradiction. That is, $N_{\M_1}(F_1)=0$. Thus, $G_1$ has deficit $(q-1,1,1)$ and $\lambda(G_1)=2t$.

Now, among all graphs in $\C$ with edge-connectivity exactly $2t$ and deficit $(q-1,k,k)$, choose one with the maximum possible $k$. Since $G_1$ has deficit $(q-1,1,1)$ and $\lambda(G_1)=2t$, the set of feasible values of $k$ is nonempty. Moreover, $k$ clearly has an upper bound $r$. Hence there exists a largest feasible integer $k$. Choose a corresponding graph $G_k$. By definition, there exist $z_k\in V(G_k)$ and $S_k,F_k\subseteq \partial_{G_k}(z_k)$ with $S_k\cap F_k=\emptyset$, $|S_k|=q-1$ and $|F_k|=k$ such that every $t$-packing $\M_k$ of $G_k$ that saturates $S_k$ satisfies
\begin{equation}\label{k-k=0}
N_{\M_k}(F_k)\le k-k=0.
\end{equation}
Since $S_k\cap F_k=\emptyset$, we have
\begin{equation}
k=|F_k|\le |\partial_{G_k}(z_k)|-|S_k|= r-(q-1).
\end{equation}
By the minimality of $q$ and $|S_k| = q-1$, there exists a $t$-packing $\M_k'$ of $G_k$ saturating $S_k$. By \eqref{k-k=0}, we have $N_{\M_k'}(F_k)\le k-k=0.$ Hence we have
\begin{equation*}
t=N_{\M_k'}(\partial_{G_k}(z_k))=N_{\M_k'}(\partial_{G_k}(z_k)\setminus F_k)\le |\partial_{G_k}(z_k)|-|F_k|=r-k.
\end{equation*}
That is,
\begin{equation}\label{k-r-t}
k\le r-t.
\end{equation}
Since $q-1\le t-1$, by \eqref{k-r-t}, we have
\begin{equation}\label{r-q+1}
k+1\le r-(t-1)\le r-(q-1).
\end{equation}
Recall that $G_1$ has deficit $(q-1,1,1)$ and $G_k$ has deficit $(q-1,k,k)$. By \eqref{k-r-t} and \eqref{r-q+1}, $G_1$ and $G_k$ satisfy the conditions of Lemma \ref{lem:add}. Moreover, $\lambda(G_1)=\lambda(G_k)=2t$.
Hence by Lemma \ref{lem:add}, there exists a graph $G\in \C$ with $\lambda(G)=2t$ and deficit $(q-1,k+1,k+1)$, contradicting the maximality of $k$. So $q=1$.

The lemma thus holds.
\end{proof}

\noindent {\bf Proof of Theorem \ref{eq:main}.} Let $t\ge 2$ and $r\ge 2t$. Let $n=r-t+1$ and take the complete bipartite graph $K_{n,n}$ with bipartition
$$A=\{u_1,\ldots,u_n\}\;\;\text{and}\;\; B=\{v_1,\ldots,v_n\}.$$
Add $t-1$ parallel copies of each edge $u_iv_i$ for $i\in\bf{[n]}$, and denote the resulting graph by $K$. Since $n+t-1=r$, $K$ is an $r$-regular bipartite graph. We claim that $\lambda(K)=r$. Let $U\subsetneq V(K)$ and $U\neq \emptyset$. Without loss of generality, we may assume that $d:=|U|\le n$. If $|U|=1$, then $|\partial_K(U)|=r$. Otherwise, let $a=|U \cap A|$ and $b=|U \cap B|$. Since $2 \le d=a+b\le n$, we have
$$|\partial_K(U)|\ge |\partial_{K_{n,n}}(U)|=nd-2ab\ge nd-d^2/2\ge2(n - 1)=2(r - t)\ge r,$$
where the second inequality holds from $d^2=(a+b)^2\ge 4ab$ and the third inequality holds from the function $f(d)=nd-d^2/2$ is nondecreasing on $2\le d\le n$. Thus $\lambda(K)=r$. It follows that $K \in \mathcal{C}$.

\begin{figure}
  \centering
\scalebox{0.6} {\includegraphics{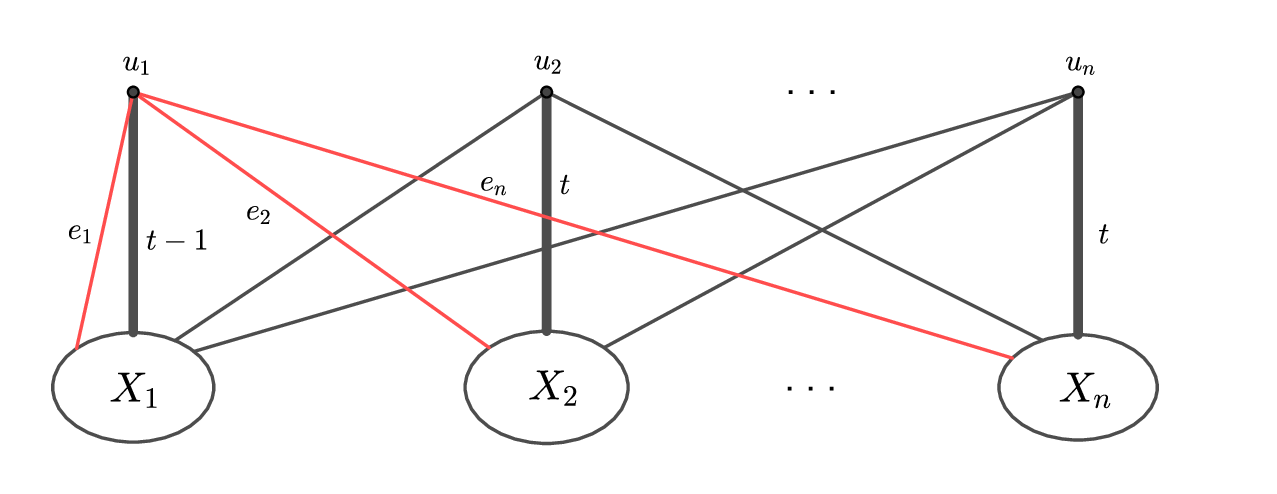}}
\caption{\ The graph $G$ constructed in the proof of Theorem \ref{eq:main}. The edges of $F$ are highlighted in red.}\label{Knn}
\end{figure}

By Lemma \ref{1-forbidden}, we take $n$ pairwise vertex-disjoint copies
$G_1,G_2,\ldots,G_n$, all vertex-disjoint from $K$, of a $1$-forbidden graph in $\mathcal{C}$ with edge-connectivity $2t$. Thus, for each $i\in \bf{[n]}$, there exist $z_i\in V(G_i)$ and $e_i\in \partial_{G_i}(z_i)$ such that no $t$-packing of $G_i$ saturates $\{e_i\}$. For each $i\in\bf{[n]}$, let $X_i=V(G_i)\setminus \{z_i\}$ and $f_i=u_1v_i\in E(K_{n,n})$. So $f_i\in E(K)$. Starting with $H_0:=K$, we successively choose a bijection
$$\pi_i:\partial_{G_i}(z_i)\rightarrow\partial_{H_{i-1}}(v_i)$$
such that $\pi_i(e_i)=f_i$, and let
$$H_i:=(G_i\circ H_{i-1})_{z_i,v_i,\pi_i}$$
for $i\in \bf{[n]}$. Let $G:=H_n$ (see Fig. \ref{Knn}). By Lemma~\ref{lem:splice}, we have $G\in\C$ and $\lambda(G)=2t$, since $K,G_1,\ldots,G_n\in \C$ and $\lambda(G_i)=2t$ for each $i\in \bf{[n]}$.

For notational convenience, we continue to denote by $e_i$ the edge of $G$ corresponding to $e_i\in E(G_i)$ arising from the splicings determined by $\pi_i$, where $i\in [n]$. Let $F=\{e_1,\ldots,e_n\}$. Then $F\subseteq\partial_G(u_1)$ and $|F|=n$.

Suppose, to the contrary, that $G$ admits a $t$-packing $\M$. For any $M\in\M$, it is clear that $\abs{M\cap\partial_G(X_i)}\ge1$, since $|X_i|$ is odd for each $i\in \bf{[n]}$. On the other hand, $E_G(X_i,X_j)=\emptyset$ for $1\le i< j\le n$ and $A$ is an independent set of size $n$. Therefore, $\partial_G(A)=\bigcup_{i=1}^n\partial_G(X_i)$ and
\begin{equation}
n=|M\cap \partial_G(A)|=\left|M\cap \bigcup_{i=1}^n\partial_G(X_i)\right|=\sum_{i=1}^n\abs{M\cap\partial_G(X_i)}\ge n,
\end{equation}
which implies that for every $M\in \M$, $|M\cap\partial_G(X_i)|=1$ for each $i\in \bf{[n]}$. So by Lemma \ref{restriction}, the $t$-packing $\M$ induces a $t$-packing $\M_i$ of $G_i$ for each $i\in \bf{[n]}$. Since $G_i$ is a $1$-forbidden graph, by the choice of $e_i$, $\M_i$ does not use $e_i$ for each $i\in \bf{[n]}$, which implies that $\M$ does not use these edges $e_1,\ldots,e_n$. So $N_{\M}(F)=0$. Thus,
\begin{equation*}
 t=N_{\M}(\partial_G(u_1))=N_{\M}(\partial_G(u_1)\setminus F)\le |\partial_G(u_1)|-|F|=r-\abs F=r-n=t-1,
\end{equation*}
a contradiction. Thus $G$ admits no $t$-packing, and $p(G)\le t-1$.

This completes the proof of Theorem \ref{eq:main}.

\vspace{2mm}
\noindent\textbf{Declarations}

\vspace{2mm}
\noindent{\bf Conflict of interest.} The authors declare that they have no conflict of interest.

\noindent\textbf{Declaration of AI usage}

The authors became aware of Conjecture \ref{MMSW-conj.} when the preprint of \cite{MMSW2024} first appeared on arXiv in August 2022 (arXiv:2208.14835). The authors developed some preliminary ideas for the conjecture and shared them with ChatGPT-6.2 Astra. In particular, ChatGPT formulated Lemma \ref{lem:add} and provided a complete proof of it. All suggestions generated by ChatGPT have been verified, streamlined, and refined by the authors, and the authors take full responsibility for the correctness and originality of this work.

\end{sloppypar}
\end{document}